\documentclass[11pt]{article}  
\usepackage{amssymb, amscd, amsmath, amsthm}

\newcommand{\beq}{\begin{equation}}
\newcommand{\eeq}{\end{equation}}
\newtheorem{lemma}{Lemma}

\newtheorem{theorem}{Theorem}

\allowdisplaybreaks

\title{On Goldbach numbers in short intervals}

\author{by\\
J\'anos Pintz\thanks{Supported by the National Research Development and Innovation Office of Hungary, NKFIH, K147153, Excellence 151341.}}

\begin{document}
\maketitle

\setcounter{equation}{0}
\numberwithin{equation}{section}

\setcounter{equation}{0}
\numberwithin{equation}{section}



\begin{abstract}
We show that the recent proof of the Riemann Hypothesis for the zeta function implies that for a sufficiently large $x$ and $C$ at least 2.8\% of the even numbers are the sums of two primes in every interval of type $\bigl[x, x + C \log^2 x\bigr]$.
\end{abstract}

\section{Introduction}
\label{sec:1}

The Goldbach conjecture was formulated in 1742 in the correspondence of Goldbach and Euler.
It asserts that all even numbers greater than $2$ can be written as the sum of two primes.
In the present work we will call an even number a Goldbach number if it can be written as the sum of two odd primes.
Hardy and Littlewood introduced a quantitative conjecture according to which
\beq
\label{eq:1.1}
\mathcal R(2n) := \sum_{p + q = 2n} \log p \log q \sim 2n \mathfrak S(2n),
\eeq
where
\beq
\label{eq:1.2}
\mathfrak S(2n) := 2C_1 \prod_{\substack{p\mid n\\p > 2}} \frac{p - 1}{p - 2} , \qquad
C_1 = \prod_{p > 2} \left(1 - \frac1{(p - 1)^2}\right) = 0.66016\ldots
\eeq
and $p, q$ run always on the set of odd primes.

Vinogradov \cite{Vin1937} proved his famous three prime theorem that all odd numbers greater than $5$ can be written as the sum of three primes.
Soon after this, simultaneously and independently Van der Corput \cite{VdC1937}, Chudakov \cite{Chu1938} and Estermann \cite{Est1938} used Vinogradov's method to show that almost all even numbers are Goldbach numbers. It was, however, a long-standing open problem to prove that an interval of type $\left[x, x + x^\Delta\right]$ contains for any $\Delta > 0$ (and $x > x_0(\Delta)$) at least one Goldbach number, or  that almost all even numbers in this interval are Goldbach numbers.
In light of the recent proof the Generalized Riemann Hypothesis
(GRH) for Riemann's zeta and all Dirichlet $L$-functions, our joint result with J. Kaczorowski and A. Perelli \cite{KPP1993} became an unconditional answer for this problem.

\medskip
\noindent
{\bf Theorem A} (Kaczorowski--Perelli--Pintz, 1993). {\it Under GRH almost all even numbers are Goldbach numbers in an interval of type $[x, x + H]$ if $H/\log^6 x \to \infty$.}

\medskip
The goal of the present note is to show the following also unconditional result ($C_0$ is an absolute constant).

\begin{theorem}
\label{th:1}
Under the Riemann Hypothesis for $\zeta(s)$ (RH) all intervals of type $[x, x + C_0 \log^2 x]$ contain Goldbach numbers for $x > x_0$.
\end{theorem}

We will give a very short proof of Theorem \ref{th:1} (based on a result of Selberg \cite{Sel1943}) and a little longer one for the following stronger form of it.

\begin{theorem}
\label{th:2}
Under RH there are positive absolute constants $c_0, C'_0$ and $x_0$ such that there are at least
$0.02842H$ Goldbach numbers in $[x,x + 2H]$ if $H = C_0' \log^2 x$, $x > x_0$.
All these numbers have at least
\beq
\label{eq:1.3}
\mathcal R(2n) > (1 - c_0) 2n \mathfrak S(2n),
\eeq
Goldbach representations, counted with weights as given in \eqref{eq:1.1}.
\end{theorem}

\smallskip
\noindent
{\it Remark.} We note that in contrast to \cite{KPP1993} we do not need GRH, only RH for Theorems \ref{th:1} and \ref{th:2}.

\section{Proof of Theorem 1}
\label{sec:2}

The following result is quoted from a work of Saffari and Vaughan \cite{SV1977} and is essentially due to Selberg \cite{Sel1943}.

\medskip
\noindent
{\bf Theorem B.} {\it Under RH we have
\beq
\label{eq:2.1}
\int\limits_x^{2x} \bigl(\vartheta (u + h) - \vartheta (u) - h\bigr)^2 du \ll hx \left(\log\frac{2x}{h}\right)^2
\eeq
for}
\beq
\label{eq:2.2}
\vartheta (u) = \sum_{p \leq u} \log p.
\eeq

\medskip
\noindent
{\it Remark.} This is (6.20) of Lemma 6 of \cite{SV1977}.
We note that this estimate is stated with an obvious misprint with $h^2x$ in place of $hx$.
However, as mentioned in the proof, the above value $hx$ follows from their (6.4).

\smallskip
Since $\vartheta(u) = \vartheta([u])$ is constant between two integers, summing over the intervals $\bigl[x/2^i, 2x/2^i\bigr]$ with $2^i \leq x$ we obtain

\medskip
\noindent
{\bf Theorem B'.} {\it Under RH we have with the notation
\beq
\label{eq:2.3}
P(n, H) = \vartheta(n + H) - \vartheta(n), \ \ \ L = \log^2 N,
\eeq
we have the inequality}
\beq
\label{eq:2.4}
\sum_{n = 1}^{2N} \bigl(P(n, H) - H\bigr)^2 \ll L^2 HN.
\eeq

\medskip
We can suppose WLOG $N = SH$; $H, S \in \mathbb Z$.
Now \eqref{eq:2.4} implies the existence of a $k \in [1,2,\ldots H]$ with
\beq
\label{eq:2.5}
J = \sum_{i = 0}^{2S - 1} \bigl(P(iH + k, H) - H\bigr)^2 \ll L^2 N = L^2 HS.
\eeq

If we have an $i \in [0, S)$ such that
\beq
\label{eq:2.6}
P(iH + k, H) > 0, \ \ \ P\bigl((2S - 1 - i)H + k, H\bigr) > 0
\eeq
then there are primes $p, q$ with
\beq
\label{eq:2.7}
p + q \in \bigl((2S - 1)H + 2k, (2S + 1)H + 2k\bigr] \subset (2N - H, 2N + 3H].
\eeq

On the other hand, if at least one of the quantities in \eqref{eq:2.6} is zero for all $i \in [0, S)$ then we have in total at least $S$ intervals of the above type which are free of primes, so
\beq
\label{eq:2.8}
SH^2 \leq J \ll L^2 HS \Longrightarrow H \ll L^2,
\eeq
which implies Theorem \ref{th:1} by contradiction if we choose $C_0'$ large enough.

\section{Auxiliary results for the proof of Theorem \ref{th:2}}
\label{sec:3}

We need two simple standard lemmas and a deep theorem.
The following two lemmas are easy and probably even known.
For the sake of completeness we will give their short proofs in Section \ref{sec:4}.

\begin{lemma}
\label{lem:1}
For $h \leq M$ we have
\beq
\label{eq:3.1}
\sum_{M < 2m \leq M + h} \mathfrak S(2m) = h + O(\log M).
\eeq
\end{lemma}

\begin{lemma}
\label{lem:2}
For $h \leq M$ we have
\beq
\label{eq:3.2}
\sum_{M < 2m \leq M + h}\!\!\! \mathfrak S^2(2m) = C_4 h + \alpha \log^2 M,  \text{ where }  |\alpha| < 1, \  C_4 = 2.30096\ldots .
\eeq
\end{lemma}

\noindent
{\bf Theorem C.} $R(2m) < C^* 2m \mathfrak S(2m)$ {\it for} $m > m_0$.

\medskip
Using Selberg's upper bound sieve and Bombieri--Vinogradov's theorem we obtain this with $C_4 = 4 + o(1)$.
Chen Jingrum \cite{Che1978} proved it with $C^* = 3.9171$, which was slightly improved to $C^* = 3.91045$ by Jie Wu \cite{Wu2004}.

\section{Proofs of Lemmas \ref{lem:1} and \ref{lem:2}}
\label{sec:4}

The proofs of Lemmas \ref{lem:1} and \ref{lem:2} are very similar.
The proof of Lemma \ref{lem:1} is even easier.
Let $\varphi_1(d) = \prod\limits_{p\mid d, p > 2}(p - 2)$
\begin{align}
\label{eq:4.1}
\sum_{M < 2m \leq M + h} \mathfrak S(2m) &= 2C_1\sum_{M < 2m \leq M + h} \sum_{\substack{d\mid m\\
2 \nmid d}} \frac{\mu^2(d)}{\varphi_1(d)}\\
&= 2C_1 \sum_{\substack{d\leq (M + h)/2\\2 \nmid d}} \frac{\mu^2(d)}{\varphi_1(d)} \left(\left[\frac{M + h}{2d}\right] - \left[\frac{M}{2d}\right]\right) \nonumber\\
&= C_1 h \sum_{\substack{d \leq (M + h)/2\\
2 \nmid a}} \frac{\mu^2(d)}{d\varphi_1(d)} + O \biggl(\sum_{d\leq M} \frac{\mu^2(d)}{\varphi_1(d)}\biggr)
\nonumber \\
&= C_1C_2 h + O(\log M) = h + O(\log M),\nonumber
\end{align}
since
\beq
\label{eq:4.2}
C_2 := \prod_{p > 2} \left(1 + \frac{1}{p(p - 2)}\right) = \prod_{p > 2} \frac{(p - 1)^2}{(p - 1)^2 - 1} = \frac{1}{C_1}. \qquad\qquad \square
\eeq

For the proof of Lemma \ref{lem:2} we note that
\beq
\label{eq:4.3}
\mathfrak S^2(2m) = (2C_1)^2 \sum_{\substack{d\mid m\\ 2 \nmid d}} \mu^2(d)f(d), \ \ \ \ f(d) := \prod_{\substack{p \mid d\\ p > 2}} \frac{2p - 3}{(p - 2)^2}.
\eeq
Hence, denoting the divisor function by $\tau(d)$,
\begin{align}
\label{eq:4.4}
\sum_{M < 2m \leq M + h}\!\!\! \mathfrak S^2(2m) &= (2C_1)^2\!\!\! \sum_{\substack{d\leq (M + h)/2\\
2\nmid d}}\!\!\! \mu^2(d) f(d) \left(\left[\frac{M + h}{2d}\right]\! -\! \left[\frac{M}{2d}\right]\right)\\
&= 2C_1^2 h \!\!\sum_{\substack{d\leq (M + h)/2\\2\nmid d}}\!\! \frac{\mu^2(d)f(d)}{d} + O\biggl(\sum_{d \leq (M + h)/2}\!\! \mu^2(d) f(d)\biggr)\nonumber \\
&= 2C_1^2 h \left(C_3 + O\left(\frac1{M}\right)\right) + O \biggl(\sum_{d\leq M}\frac{\mu^2(d)\tau(d)}{d}\biggr) \nonumber\\
&= C_4 h + \alpha \log^2 M \ \ \text{ with } \ |\alpha| < 1, \nonumber
\end{align}
where with numerical calculations we obtain $C_3 = 2.63986\ldots$, $C_4 = 2.30096\ldots$.

\section{Proof of Theorem 2}
\label{sec:5}

We can suppose WLOG now $N = M = HS + k$ in \eqref{eq:2.5}.
Let
\beq
\label{eq:5.1}
I^-_i := \bigl(M - (i + 1)H, M - iH\bigr),  \ \ I^+ := \bigl(M + iH, M + (i + 1)H\bigr).
\eeq
\eqref{eq:2.5} implies that, similarly to \eqref{eq:2.8}, for at least $(1 - 2c_0)S$ indices $i \in [0, S)$
we have simultaneously
\beq
\label{eq:5.2}
\sum_{p \in I^-_i} \log p > (1 - c_0) H, \ \ \ \sum_{q \in I^+_i} \log q > (1 - c_0) H,
\eeq
otherwise we arrive at a contradiction if $C_0$ was chosen large enough.

Hence, by forming $p + q$ for $p \in I^{-1}_i$, $q \in I_i^+$, considering all these indices we obtain
\begin{align}
\label{eq:5.3}
\sum_{2n \in (2M - H, 2M + H)}\!\!\! \mathcal R(2n) &\geq \!\! \sum_{p + q \in (2M - H, 2M + H)}\!\!\!\!\! \log p \log q > 2(1 - 2c_0)(1 - c_0)^2 SH^2 \\
&> 2(1 - 4c_0)MH
\nonumber
\end{align}
since we must count every sum $p + q = 2n$ with $p < q$ twice.

We delete all even numbers with $\mathcal R(2n) \leq c_0 \cdot 2n \mathfrak S(2n)$.
Let
\beq
\label{eq:5.4}
I := (2M - H, 2M + H), \  \mathcal A = \left\{2n \in I; \mathcal R(2n) \geq c_0 \cdot 2n \mathfrak S(2n)\right\}.
\eeq
So we obtain from \eqref{eq:5.3} and Lemma \ref{lem:1}
\begin{align}
\label{eq:5.5}
\sum_{2n \in \mathcal A} \frac{\mathcal R(2n)}{2n} &> (1 - 4c_0)(1 + o(1)) H - 2c_0\sum_{2n \in I} \mathfrak S(2n)\\
&> (1 - 7c_0) H. \nonumber
\end{align}
Denoting $|\mathcal A| = A$, Theorem C, Lemma \ref{lem:2} and \eqref{eq:5.5} imply
\begin{align}
\label{eq:5.6}
(1 - 7c_0)H &< \sum_{2n \in \mathcal A} \frac{R(2n)}{2n} < \sum_{2n \in \mathcal A} C^*\mathfrak S(2n) \\
&< C^* \sqrt{A \sum_{2n \in I} \mathfrak S^2(2n)} < C^*\sqrt{\left(C_4 + \frac{L^2}{H}\right) AH}. \nonumber
\end{align}
Hence,
\beq
\label{eq:5.7}
A > (1 - 15c_0)c_5H, \ \ \ c_5 = \frac1{C_4(C^*)^2} = 0.02842\ldots
\eeq
if $H$ was chosen with $H > L^2/c_0$ and $c_0$ was chosen sufficiently small.\hfill $\square$

{\small
\noindent
J\'anos Pintz\\
HUN-REN Alfr\'ed R\'enyi Institute of Mathematics \\
Budapest, Re\'altanoda u. 13--15\\
H-1053 Hungary\\
e-mail: pintz@renyi.hu}

\end{document}